\documentclass[12pt]{amsart}
\usepackage{amssymb,amsmath,amsthm,mathrsfs,multirow,xcolor,framed,url}
\usepackage[pdftex,
        pdfauthor={Titus Pavlovic},
         pdftitle={On a construction of the Mathieu-McKay-Thompson series using Zwegers' mu-function},
         pdfsubject={MATHEMATICS},
         pdfkeywords={},
         pdfproducer={Latex with hyperref},
         pdfcreator={pdflatex}]{hyperref}
\usepackage[english]{babel}% englisches Sprachpaket wird geladen
\usepackage[T1]{fontenc} % westeuropäische Codierung wird verlangt
\usepackage[utf8]{inputenc} % Umlaute werden erlaubt
\usepackage{graphicx} % Graphiken und Bilder können eingebunden werden
\usepackage{color}  % Erlaubt die Benutzung der Namen im Farbpaket und deren Änderung
\usepackage{amsmath} % Erweiterung für den Mathe-Satz
\usepackage{amssymb} % alle Zeichen aus msam und msmb werden dargestellt
\usepackage{tabularray}
\usepackage{enumerate} % erlaubt Nummerierungen 
\usepackage{url} % Dient zur Auszeichnung von URLs; setzt die Adresse in Schreibmaschinenschrift.
\usepackage[center]{caption}  % Bildunterschrift wird zentriert
\usepackage{subfigure} % mehrere Bilder können in einer fugure-Umgebung verwendet werden
\usepackage{longtable} % Diese Umgebung ist ähnlich definiert wie die tabular-Umgebung, erlaubt jedoch mehrseitige Tabellen.
\usepackage{paralist} % Modifikation der bereits bestehenden Listenumgebungen
\usepackage{lmodern}% Für die Schrift
\usepackage{amsthm} % erlaubt die Benutzung von eigenen Theoremen
\usepackage{hyperref} % Links und Verweise werden innerhalb von PDF Dokumenten erzeugt
\usepackage{bbm}%%%%%%%%%%%%%%%%%%%HAB ICH EINGEFÜGT
\usepackage{mathtools}%HAB ICH EINGEFÜGT
\usepackage{amsthm}%HAB ICH EINGEFÜGT
\usepackage{wrapfig} % Das Paket ermöglicht es von Schrift umflossene Bilder und Tabellen einzufügen.
\numberwithin{equation}{section} % Nummerierungen der Gleichungen, die durch equation erstellt werden, sind gebunden an die section
\usepackage{latexsym} % LaTeX-Symbole werden geladen
\usepackage{tikz} % Erlaubt es mit tikz zu zeichnen
\usepackage{tabularx} % Erlaubt Tabellen 
\usepackage{algorithm} % Erlaubt Pseudocode
\usepackage{color} % Farbpaket wird geladen
\usepackage{stmaryrd} % St Mary Road Symbole werden geladen
\usepackage{float}
\usepackage{placeins}
\newtheorem{theorem}{Theorem}[section]
\newtheorem{lemma}[theorem]{Lemma}
\newtheorem{cor}[theorem]{Corollary}

\newtheorem{prop}[theorem]{Proposition}

\theoremstyle{definition}
\newtheorem{definition}[theorem]{Definition}
\newtheorem{example}[theorem]{Example}

\theoremstyle{remark}
\newtheorem{remark}[theorem]{Remark}

\numberwithin{equation}{section}

\newcommand\nutwid{\overset {\text{\lower 3pt\hbox{$\sim$}}}\nu}

\newcommand{\SLZ}{\mbox{SL}_2(\mathbb{Z})}
\newcommand{\uhp}{\mathbb{H}}  %upper half plane

\newcommand\Z{\mathbb{Z}}
\newcommand\C{\mathbb{C}}
\allowdisplaybreaks
\newcommand{\beqs}{\begin{equation*}}
\newcommand{\eeqs}{\end{equation*}}
\newcommand{\beq}{\begin{equation}}
\newcommand{\eeq}{\end{equation}}
\DeclareMathOperator{\ord}{ord}

\begin{document}

\title[A construction of the Mathieu -- McKay -- Thompson series]{A Construction of the Mathieu -- McKay -- Thompson Series of Mathieu Moonshine using Zwegers' $\mu$ -- Function}
%\date{\today}

\author{Titus Pavlovic}
\address{Titus Pavlovic. Faculty of Mathematics and Natural Sciences, Department of Mathematics and Computer Science, Division of Mathematics, University of Cologne, Weyertal 86 -- 90, 50931, Cologne, Germany}
\email{tpavlov1@smail.uni-koeln.de}
\author{Sander Zwegers}
\address{Sander Zwegers. Faculty of Mathematics and Natural Sciences, Department of Mathematics and Computer Science, Division of Mathematics, University of Cologne, Weyertal 86 -- 90, 50931, Cologne, Germany}
\email{szwegers@uni-koeln.de}


%\keywords{Modular form, Mathieu Moonshine, Mathieu -- McKay --Thompson series}

%Comments are welcome. This paper is a slightly revised version of an unpublished manuscript from January 2026.

%\begin{abstract}
%Mathieu Moonshine attaches a (mock) modular form of weight $\frac{1}{2}$ to each conjugacy class of the largest Mathieu group $M_{24}$. 
%Two of these \emph{Mathieu -- McKay -- Thompson series} are already known to be expressible in terms of Zwegers' $\mu$ -- function. To generalise this, we begin by connecting Zwegers' $\mu$ -- function with the Weierstrass $\wp$ -- function. Together with results on Zwegers' $\mu$ -- function from the second author's PhD thesis, this framework enables us to present a uniform construction of some Mathieu -- McKay -- Thompson series using Zwegers' $\mu$ -- function.
%\end{abstract}

\begin{abstract}
Mathieu Moonshine attaches a (mock) modular form of weight $\frac{1}{2}$ to each element of the largest Mathieu group $M_{24}$. Here, we present a uniform construction of some of these functions using Zwegers' $\mu$ -- function.
\end{abstract}

\maketitle
\section{Introduction and Statement of Results}\label{sect1}
In 2010, Eguchi, Ooguri and Tachikawa \cite{Notes} made a stunning observation connecting a mock modular form with the largest Mathieu group $M_{24}$. 

To describe it, let $z\in\C$, $\tau\in\uhp$ and $q\coloneqq e^{2\pi i\tau}$ throughout. We define the holomorphic Jacobi theta function $\vartheta:\C\times\mathbb{H}\longrightarrow\C$ by \cite[p. 8]{Zwegersthesis}
\[
\vartheta(z;\tau)\coloneqq \sum_{\nu\in\frac{1}{2}+\Z}q^{\frac{\nu^2}{2}}e^{2\pi i\nu(z+\frac{1}{2})}
\]
and Zwegers' meromorphic function $\mu:\C\times\C\times\uhp\longrightarrow\C$ by \cite[p. 8]{Zwegersthesis}, \cite[p. 5]{ZwegersMulti}
\[
\mu(u,v;\tau)\coloneqq \frac{e^{\pi i u}}{\vartheta(v;\tau)}\sum_{\lambda\in\Z}\frac{(-1)^\lambda q^{\frac{\lambda^2+\lambda}{2}}e^{2\pi i \lambda v}}{1-q^\lambda e^{2\pi i u}}.
\]
The function $\mu$ is studied in detail in Chapter 1 of \cite{Zwegersthesis}. 
We set $\mu_0(z;\tau)\coloneqq i\cdot\mu(z,z;\tau)$.

Eguchi, Ooguri and Tachikawa \cite[pp. 2 -- 3]{Notes} observed that the first few Fourier coefficients $45$, $231$, $770$, $\dots$ of
\[
H(\tau)\coloneqq-8\cdot\Bigl(\mu_0\Bigl(\frac{1}{2};\tau\Bigr)+\mu_0\Bigl(\frac{\tau}{2};\tau\Bigr)+\mu_0\Bigl(\frac{\tau+1}{2};\tau\Bigr)\Bigr)=2q^{-\frac{1}{8}}(-1+45q+231q^2+770 q^3+\mathcal{O}(q^4))
\]
coincide with sums of dimensions of irreducible representations of the largest Mathieu group $M_{24}$. Thus, it was conjectured that there exists an infinite -- dimensional graded $M_{24}$ -- module whose \emph{graded dimensions} are the Fourier coefficients of $H$, \cite[p. 335]{BringmannBuch}.

More generally, by replacing graded dimensions with \emph{graded traces}, candidates for the \emph{Mathieu -- McKay -- Thompson series} $H_g$, for each $g\in M_{24}$, were proposed by Cheng \cite{ChengK3}, Eguchi and Hikami \cite{Note}, and Gaberdiel, Hohenegger and Volpato \cite{Gaberdiel}, \cite{Gaberdiel2}: They determined holomorphic modular forms $F_g$ of weight $2$ on $\Gamma_0(n_g)$ with multiplier $e^{2\pi i \frac{cd}{N_g}}$ and transformation given by \cite[pp. 330 -- 331]{Gannon} 
\begin{equation}\label{tt}
F_g\Bigl(\frac{a\tau+b}{c\tau+d}\Bigr)=e^{2\pi i \frac{cd}{N_g}}\cdot(c\tau+d)^2\cdot F_g(\tau)
\end{equation}
for all $\begin{psmallmatrix} a& b\\ c & d\end{psmallmatrix}\in\Gamma_0(n_g)$ and defined \cite[p. 32 -- 33]{Proof}
\begin{equation}\label{HHH}
H_g(\tau)\coloneqq\frac{\chi_g}{24}\cdot H(\tau)-\frac{F_g(\tau)}{\eta^3(\tau)}.
\end{equation}
\begin{table}[H]
\centering
%\caption{Table45}
\resizebox{\textwidth}{!}{
\begin{tblr}
{
colspec = {c c c c c c c}, % center all columns
vline{2-7} = {1-22}{},
hline{2-22},
}
$[g]$ & cycle shape & $n_g$ & $h_g$ & $N_g$ & $\chi_g$&$F_g(\tau)$ \\
$1A$   & $1^{24}$   & $1$    & $1$    & $1$    & $24$     & $0$\\  
$2A$ & $1^{8}2^8$	&$2$ &$1$&$2$&$8$& $16\Lambda_2(\tau)$\\
$2B $& $2^{12}$ 		&$2$&$2$&$4$&$0$& $-24\Lambda_2(\tau)+8\Lambda_4(\tau)=2\eta^8(\tau)/\eta^4(2\tau)$\\
$3A$&$1^63^6$		&$3$&$1$&$3$&$6$& $6\Lambda_3(\tau)$\\
$3B$&$3^8$		&$3$&$3$&$9$&$0$& $2\eta^6(\tau)/\eta^2(3\tau)$\\
$4A$& $2^4 4^4$		&$4$&$2$&$8$&$0$& $4\Lambda_2(\tau)-6\Lambda_4(\tau)+2\Lambda_8(\tau)=2\eta^8(2\tau)/\eta^4(4\tau)$\\
$4B$&$1^4 2^2 4^4$		&$4$&$1$&$4$&$4$& $4(-\Lambda_2(\tau)+\Lambda_4(\tau))$\\
$4C$&$4^6$		&$4$&$4$&$16$&$0$&$ 2\eta^4(\tau)\eta^2(2\tau)/\eta^2(4\tau)$\\
$5A$&$1^45^4$		&$5$&$1$&$5$&$4$&$ 2\Lambda_5(\tau)$\\
$6A$&$1^22^23^26^2$		&$6$&$1$&$6$&$2$&$ 2(-\Lambda_2(\tau)-\Lambda_3(\tau)+\Lambda_6(\tau))$\\
$6B$&$6^4$		&$6$&$6$&$36$&$0$&$ 2\eta^2(\tau)\eta^2(2\tau)\eta^2(3\tau)/\eta^2(6\tau)$\\
$7AB$&$1^3 7^3$			&$7$&$1$&$7$&$3$&$ \Lambda_7(\tau)$\\
$8A$&$1^2 2^14^18^2$			&$8$&$1$&$8$&$2$&$ -\Lambda_4(\tau)+\Lambda_8(\tau)$\\
$10A$&$2^210^2$		&$10$&$2$&$20$&$0$&$ 2\eta^3(\tau)\eta(2\tau)\eta(5\tau)/\eta(10\tau)$\\
$11A$&$1^2 11^2$			&$11$&$1$&$11$&$2$&$ 2(\Lambda_{11}(\tau)-11\eta^2(\tau)\eta^2(11\tau))/5$\\
$12A$&$2^14^16^112^1$			&$12$&$2$&$24$&$0$&$ 2\eta^3(\tau)\eta^2(4\tau)\eta^3(6\tau)/(\eta(2\tau)\eta(3\tau)\eta^2(12\tau))$\\
$12B$&$12^2$			&$12$&$12$&$144$&$0$&$ 2\eta^4(\tau)\eta(4\tau)\eta(6\tau)/(\eta(2\tau)\eta(12\tau))$\\
$14AB$&$1^1 2^1 7^114^1$			&$14$&$1$&$14$&$1$&$ (-\Lambda_2(\tau)-\Lambda_7(\tau)+\Lambda_{14}(\tau)-14\eta(\tau)\eta(2\tau)\eta(7\tau)\eta(14\tau))/3$\\
$15AB$&$1^1 3^1 5^115^1$		&$15$	&$1$&$15$&$1$&$ (-\Lambda_3(\tau)-\Lambda_5(\tau)+\Lambda_{15}(\tau)-15\eta(\tau)\eta(3\tau)\eta(5\tau)\eta(15\tau))/4$\\
$21AB$&$3^1 21^1$			&$21$&$3$&$63$&$0$&$ 7\eta^3(\tau)\eta^3(7\tau)/(3\eta(3\tau)\eta(21\tau))-\eta^6(\tau)/(3\eta^2(3\tau))$\\
$23AB$&$1^1 23^1$			&$23$&$1$&$23$&$1$&$ (\Lambda_{23}(\tau)-23f_{23,1}(\tau)-69f_{23,2}(\tau))/11$\\
\end{tblr}
}			
\caption{\label{Table1} \footnotesize{\cite[pp. 2, 9]{ChengAuto}, \cite[pp. 32 -- 33]{Proof} For each conjugacy class $[g]$ of $M_{24}$, named as in \cite{Atlas}, we list the cycle shape and the order $n_g$. The value $h_g$ denotes the length of the shortest cycle, $N_g$ is given by $N_g\coloneqq n_gh_g$ and $\chi_g$ is the number of cycles of length $1$. We also list the modular form $F_g$ which defines $H_g$ by \eqref{HHH}. We refer to \eqref{elln} and the text following Proposition \ref{222} for the definitions of $\Lambda_N$, $f_{23,1}$ and $f_{23,2}$}.}
\end{table}
The values $n_g$, $N_g$, $\chi_g$ and the modular forms $F_g$ can be found in Table \ref{Table1}; the Dedekind $\eta$ -- function is given by 
\[
\eta(\tau)\coloneqq q^{\frac{1}{24}}\cdot \prod_{n=1}^\infty (1-q^n).
\]
Note that $\chi_g\neq 0$ is equivalent to $h_g=1$, in which case the multiplier in \eqref{tt} is trivial. In this case, $\chi_g$ can be expressed uniformly as 
\[
\chi_g=\frac{24}{[\mathrm{SL}_2(\Z):\Gamma_0(N)]},
\]
where we recall ($\varphi$ is the Euler $\varphi$ -- function)
\begin{align*}
[\mathrm{SL}_2(\Z):\Gamma_0(N)]&=N\cdot\prod_{\substack{p|N\\p \text{ prime}}}\Bigl(1+\frac{1}{p}\Bigr),\\
[\Gamma_0(N):\Gamma_1(N)]&=\varphi(N)=N\cdot\prod_{\substack{p|N\\p \text{ prime}}}\Bigl(1-\frac{1}{p}\Bigr),\\
[\mathrm{SL}_2(\Z):\Gamma_1(N)]&=N^2\cdot\prod_{\substack{p|N\\p \text{ prime}}}\Bigl(1-\frac{1}{p^2}\Bigr).
\end{align*}

Using the functions $F_g$, Gannon \cite{Gannon} proved the \emph{Mathieu -- Moonshine -- Conjecture}:
\begin{theorem}\cite[p. 40]{DuncanGriffinOno}, \cite[p. 324]{Gannon}
There is a graded $M_{24}$ -- module $\displaystyle K\coloneqq \bigoplus_{n=1}^\infty K_{n-\frac{1}{8}}$ such that 
\[
H_g(\tau)=-2q^{-\frac{1}{8}}+\sum_{n=1}^\infty \mathrm{tr}(g|K_{n-\frac{1}{8}})q^{n-\frac{1}{8}}
\]
holds for all $g\in M_{24}$.
\end{theorem}
In particular, $H_g$ depends only on the conjugacy class of $g$. 

To state the following result on $H_g$, let $\nu_\eta$ be the multiplier of the Dedekind $\eta$ -- function defined by 
\[
\eta\Bigl(\frac{a\tau+b}{c\tau+d}\Bigr)=\nu_\eta(\gamma)\cdot\sqrt{c\tau+d}\cdot \eta(\tau)
\]
for $\gamma=\begin{psmallmatrix} a& b\\ c & d\end{psmallmatrix}\in\mathrm{SL}_2(\Z)$.
\begin{prop}\cite[pp. 8 -- 9]{ChengAuto}
Let $g\in M_{24}$. The Mathieu -- McKay -- Thompson series $H_g$ is a (mock) modular form of weight $\frac{1}{2}$ on $\Gamma_0(n_g)$ with shadow $\chi_g\eta^3$. Its completion 
\[
\widehat{H}_g(\tau)\coloneqq H_g(\tau)-\frac{\chi_g}{2}i\int_{-\bar{\tau}}^{i\infty}\frac{\eta^3(w)}{\sqrt{-i(w+\tau)}}dw
\]
is a harmonic Maass form of weight $\frac{1}{2}$ on $\Gamma_0(n_g)$ with transformation
\[
\widehat{H}_g\Bigl(\frac{a\tau+b}{c\tau+d}\Bigr)=e^{2\pi i \frac{cd}{N_g}}\cdot\nu_\eta^{-3}(\gamma)\cdot\sqrt{c\tau+d}\cdot \widehat{H}_g(\tau)
\]
for all $\gamma=\begin{psmallmatrix} a& b\\ c & d\end{psmallmatrix}\in\Gamma_0(n_g)$.
\end{prop}

%A uniform construction of all $H_g$ by Rademacher sums was presented in \cite{ChengRade}. 

In this paper, we will investigate the question of expressing $H_g$ by $\mu_0$: Such a connection already exists for $H_e=H$ by definition, whereas \cite[p. 454]{Note} and \cite[p. 539]{Super2} claim 
\begin{equation}\label{eq233}
H_{2A}(\tau)=-8\mu_0\left(\frac{1}{2};\tau\right).
\end{equation}
To generalise \eqref{eq233}, we will define $M_g=M_{n_g|h_g}$ in \eqref{defi5} and prove the following Theorem.
\begin{theorem}\label{th2}
Let $g\in M_{24}$ where $1<\ord (g)<10$. Then we have $H_g=M_g$.
\end{theorem}

The paper is organized as follows: In the next section, we will establish several results on $\mu_0$, which will allow us to deduce useful characterizations of $M_g$ in Sections \ref{sec3} and \ref{compl}. In Sections \ref{sec5} and \ref{sec6}, we will compare $M_g$ with the  Mathieu -- McKay -- Thompson series $H_g$ and prove Theorem \ref{th2}.

\section{The $\mu$ -- function}\label{sec2}
We begin by recalling some facts about the Jacobi theta function $\vartheta(z;\tau)$.
\begin{prop}\cite[p. 8]{Zwegersthesis}, \cite[pp. 2 -- 5, 13]{ZwegersMulti}
The Jacobi theta function 
\[
\vartheta(z;\tau)= \sum_{\nu\in\frac{1}{2}+\Z}q^{\frac{\nu^2}{2}}e^{2\pi i\nu(z+\frac{1}{2})}
\]
is an odd holomorphic function (as a function of $z$) with elliptic transformation 
\[
\vartheta(z+m\tau+n; \tau)=(-1)^{m+n}q^{-\frac{m^2}{2}}e^{-2\pi imz}\vartheta(z;\tau)
\]
for all $m, n\in\Z$ and modular transformation
\[
\vartheta\Bigl(\frac{z}{c\tau+d};\frac{a\tau+b}{c\tau+d}\Bigr)=\nu_\eta^3(\gamma)\sqrt{c\tau+d}\cdot e^{\pi icz^2/(c\tau+d)}\vartheta(z;\tau)
\]
for all $\begin{psmallmatrix} a& b\\ c & d\end{psmallmatrix}\in\mathrm{SL}_2(\Z)$.
Its zeros are simple zeros at $z=m\tau+n$, where $m,n\in\Z$.

Further, we have 
\[
\displaystyle\lim_{z\rightarrow 0}\frac{\vartheta(z;\tau)}{z}=-2\pi \eta^3(\tau).
\]
\end{prop}

\begin{prop}\label{prop2}\cite[pp. 8 -- 9]{Zwegersthesis}
$\mu_0(z;\tau) =i\cdot\mu(z,z;\tau)$ satisfies:
\begin{enumerate}
\item $\mu_0(z+m\tau +n;\tau)=\mu_0(z;\tau)$ for all $m,n\in\Z$,
\item $\mu_0(-z;\tau)=\mu_0(z;\tau)$,
\item $z\longmapsto\mu_0(z;\tau)$ is a meromorphic function, whose poles are double poles at $z=m\tau+n$, where $m,n\in\Z$. 
Further, we have
\[
\displaystyle\lim_{z\rightarrow 0}z^2 \mu_0(z;\tau)=\frac{1}{4\pi^2\eta^3(\tau)}.
\]
\end{enumerate}
\end{prop}
\begin{proof}
The first two parts can be found in \cite[pp. 8 -- 9]{Zwegersthesis}.

\emph{(3)}: The definition shows that $z\longmapsto\mu_0(z;\tau)$ can only have a pole if $\vartheta(z;\tau)$ or $1-q^\lambda e^{2\pi iz}$ vanishes. Since both vanish (of order 1) at exactly the same points $z=m\tau+n$, where $m,n\in\Z$, we conclude that $z\longmapsto\mu_0(z;\tau)$ is a meromorphic function, whose poles are double poles at $z=m\tau+n$, where $m,n\in\Z$.

The double pole of $z\longmapsto\mu_0(z;\tau)$ in $z=0$ comes from the term for $\lambda=0$. So, we obtain 
\[
\lim_{z\rightarrow 0}z^2 \mu_0(z;\tau)=\biggl(\lim_{z\rightarrow 0}\frac{iz}{\vartheta(z;\tau)}\biggr)\cdot\left(\lim_{z\rightarrow 0}\frac{z}{1-e^{2\pi iz}}\right)=\frac{1}{4\pi^2\eta^3(\tau)}.
\]\end{proof}
Let $\wp(z;\tau)$ be the Weierstrass $\wp$ -- function for the lattice $\Z\tau+\Z$.
\begin{prop}\label{lem3}
For all $z\in\C\setminus(\Z\tau+\Z)$ we have 
\[
\mu_0(z;\tau)=\frac{1}{4\pi^2\eta^3(\tau)}\cdot \wp(z;\tau)-\frac{1}{24}H(\tau).
\]
\end{prop}
\begin{proof}
Proposition \ref{prop2} shows that $z\longmapsto\mu_0(z;\tau)$ is an even elliptic function for the lattice $\Z\tau+\Z$, whose poles are double poles at $z=m\tau+n$, where $m,n\in\Z$. Thus it can be written as \cite[p. 270]{FB}
\begin{equation}\label{eq10}
\mu_0(z;\tau)=A(\tau)\wp(z;\tau)+B(\tau), 
\end{equation}
with $A(\tau), B(\tau)\in\C$. Using \eqref{eq10} in the definition of $H$ and $\wp(\frac{1}{2};\tau)+\wp(\frac{\tau}{2};\tau)+\wp(\frac{1+\tau}{2};\tau)=0$, \cite[p. 202]{FischerLieb}, we obtain 
\[
H(\tau)=-8A(\tau)\cdot\left(\wp\Bigl(\frac{1}{2};\tau\Bigr)+\wp\Bigl(\frac{\tau}{2};\tau\Bigr)+\wp\Bigl(\frac{1+\tau}{2};\tau\Bigr)\right)-24B(\tau)=-24B(\tau).
\]
To determine $A(\tau)$, we use Proposition \ref{prop2} \emph{(3)} and $\displaystyle\lim_{z\rightarrow 0}z^2 \wp(z;\tau)=1$, from which we conclude that $A(\tau)=\frac{1}{4\pi^2\eta^3(\tau)}$.
\end{proof}
Let $\displaystyle G_2(\tau)\coloneqq -\frac{1}{24}+\sum_{m=1}^\infty \sigma_1(m)q^m$ be the Eisenstein series of weight $2$ and define
\begin{equation}\label{elln}
\Lambda_N(\tau)\coloneqq N G_2(\tau)-N^2 G_2(N\tau)=\frac{N(N-1)}{24}+\mathcal{O}(q)
\end{equation}
for $N\in\Z_{\geq 1}$, which is a holomorphic modular form of weight $2$ on $\Gamma_0(N)$.

The following Lemma establishes a connection between the Weierstrass $\wp$ -- function and $\Lambda_N$.
\begin{lemma}\cite[p. 86 -- 91]{Zwegerselliptic}
For all $N\in\Z_{\geq 2}$ we have 
\begin{equation}\label{eqlemwp}
\sum_{k=0}^{N-1}\wp\Bigl(z+\frac{k}{N};\tau\Bigr)=N^2\wp(Nz;N\tau)+8\pi^2\Lambda_N(\tau).
\end{equation}
\end{lemma}
\begin{proof}
First note \cite[pp. 112 -- 113]{Koblitz}
\begin{align*}
\wp(z;\tau)&=\frac{1}{z^2}+\sum_{(m,n)\in\Z^2\setminus\{(0,0)\}}\Bigl(\frac{1}{(z-m\tau-n)^2}-\frac{1}{(m\tau+n)^2}\Bigr)\\
&=\frac{1}{z^2}+\sum_{m\in\Z}\sum_{\substack{n\in\Z\\n\neq 0, \text{ if }  m=0}}\Bigl(\frac{1}{(z-m\tau-n)^2}-\frac{1}{(m\tau+n)^2}\Bigr)\\
&=\frac{1}{z^2}+\Bigl(\sum_{m\in\Z}\sum_{\substack{n\in\Z\\n\neq 0, \text{ if } m=0}}\frac{1}{(z-m\tau-n)^2}\Bigr)+8\pi^2G_2(\tau)\\
&=\Bigl(\sum_{m\in\Z}\sum_{n\in\Z}\frac{1}{(z+m\tau+n)^2}\Bigr)+8\pi^2G_2(\tau).
\end{align*}
Since any $n\in\Z$ can be uniquely written as $n=n'N+k$, where $n'\in\Z$ and $0\leq k<N$, we obtain
\begin{align*}
\wp(Nz;N\tau)-8\pi^2G_2(N\tau)
&=\sum_{m\in\Z}\sum_{n\in\Z}\frac{1}{(Nz+mN\tau+n)^2}\\
&=\sum_{m\in\Z}\sum_{k=0}^{N-1}\sum_{n'\in\Z}\frac{1}{(Nz+mN\tau+n'N+k)^2}\\
&=\frac{1}{N^2}\sum_{k=0}^{N-1}\sum_{m\in\Z}\sum_{n'\in\Z}\frac{1}{(z+\frac{k}{N}+m\tau+n')^2}\\
&=\frac{1}{N^2}\sum_{k=0}^{N-1}\Bigl(\wp\bigl(z+\frac{k}{N};\tau\bigr)-8\pi^2G_2(\tau)\Bigr)\\
&=\frac{1}{N^2}\Bigl(\sum_{k=0}^{N-1}\wp\bigl(z+\frac{k}{N};\tau\bigr)\Bigr)-\frac{8\pi^2}{N}G_2(\tau).
\end{align*}\end{proof}
\begin{cor}\cite[p. 90]{Zwegerselliptic}\label{lem4}
For all $N\in\Z_{\geq 2}$ we have
\[
\sum_{k=1}^{N-1}\wp\Bigl(\frac{k}{N};\tau\Bigr)=8\pi^2\Lambda_N(\tau).
\]
\end{cor}
\begin{proof}
The constant term of the Laurent expansion of $\wp\bigl(z+\frac{k}{N};\tau\bigr)$ around $0$ is 
\[
\begin{cases}
\wp\bigl(\frac{k}{N};\tau\bigr), \text{if $1\leq k\leq N-1$,}\\
0, \text{\hspace{1.27cm}if $k=0$.}
\end{cases}
\]
Thus, the Corollary follows immediately by comparing the constant terms of the Laurent expansion of \eqref{eqlemwp} around $0$.
\end{proof}

Combining Proposition \ref{lem3} and Corollary \ref{lem4}, we obtain the following result.
\begin{cor}\label{cor1}
For all $N\in\Z_{\geq 2}$ we have
\begin{equation}\label{eq11}
\sum_{k=1}^{N-1}\mu_0\Bigl(\frac{k}{N};\tau\Bigr)=\frac{2}{\eta^3(\tau)}\Lambda_N(\tau)-\frac{N-1}{24}H(\tau).
\end{equation}
\end{cor}
\begin{cor}\label{cor2}
For all $N\in\Z_{\geq 2}$ we have
\begin{equation}\label{eqre}
\sum_{\substack{1\leq k\leq N \\(k,N)=1}}\mu_0\Bigl(\frac{k}{N};\tau\Bigr)=\frac{2}{\eta^3(\tau)}\biggl(\sum_{d|N}\mu(d)\Lambda_{\frac{N}{d}}(\tau)\biggr)-\frac{\varphi(N)}{24}H(\tau),
\end{equation}
where $\varphi$ is the Euler $\varphi$ -- function and $\mu$ is the Möbius $\mu$ -- function.
\end{cor}
\begin{proof}
First note that the left -- hand side of \eqref{eq11} can be written as 
\[
\sum_{1<d|N}\sum_{{\substack{1\leq k\leq d \\(k,d)=1}}}\mu_0\Bigl(\frac{k}{d};\tau\Bigr).
\] 
Thus, applying the \emph{Möbius inversion formula} \cite[p. 45]{Bundschuh} on \eqref{eq11} yields
\begin{align*}
\sum_{\substack{1\leq k\leq N \\(k,N)=1}}\mu_0\Bigl(\frac{k}{N};\tau\Bigr)&=\frac{2}{\eta^3(\tau)}\biggl(\sum_{d|N}\mu(d)\Lambda_{\frac{N}{d}}(\tau)\biggr)-\frac{1}{24}H(\tau)\Bigl(\sum_{d|N}\mu(d)\Bigl(\frac{N}{d}-1\Bigr)\Bigr)\\
&=\frac{2}{\eta^3(\tau)}\biggl(\sum_{d|N}\mu(d)\Lambda_{\frac{N}{d}}(\tau)\biggr)-\frac{\varphi(N)}{24}H(\tau).
\end{align*}\end{proof}

\begin{cor}\label{cor3}
For all $N\in\Z_{\geq 2}$ we have
\[
\eta^3(\tau)\cdot\sum_{\substack{1\leq k\leq N \\(k,N)=1}}\mu_0\Bigl(\frac{k}{N};\tau\Bigr)=\frac{[\mathrm{SL}_2(\Z):\Gamma_1(N)]}{12}+\mathcal{O}(q).
\]
\end{cor}
\begin{proof}
The constant term in the Fourier expansion of $\displaystyle\sum_{d|N}\mu(d)\Lambda_{\frac{N}{d}}(\tau)$ is \cite[pp. 48 -- 49]{Bundschuh}
\[
\frac{1}{24}\sum_{d|N}\mu(d)\frac{N}{d}\Bigl(\frac{N}{d}-1\Bigr)=\frac{1}{24}\bigl([\SLZ:\Gamma_1(N)]-\varphi(N)\bigr).
\]
Since $\eta^3(\tau)H(\tau)=-2+\mathcal{O}(q)$ holds, the desired result follows from Corollary \ref{cor2}.
\end{proof}
More generally, we can consider $\mu_0(z;\tau)$ at torsion points $z=\alpha\tau+\beta$, $(\alpha,\beta)\in\mathbb{Q}^2\setminus\Z^2$.
\begin{lemma}\label{lemvan}
Let $(\alpha,\beta)\in\mathbb{Q}^2\setminus\Z^2$ and let $N$ be the denominator of $\alpha$. Then the $N$ -- periodic function $\tau\longmapsto\eta^3(\tau)\mu_0(\alpha\tau+\beta;\tau)$ is holomorphic at $i\infty$. 

If $\alpha\notin\Z$ holds, then this function vanishes at $i\infty$.

More precisely, for all $0\leq\alpha\leq\frac{1}{2}$, we have 
\begin{align*}
\eta^3(\tau)\mu_0(\alpha\tau+\beta;\tau)= 
\begin{cases}
\displaystyle \frac{1}{4\sin^2(\pi\beta)}+\mathcal{O}(q), &\text{if $\alpha=0$,}\\
 -e^{2\pi i\beta}q^\alpha+\mathcal{O}(q^{\alpha+\frac{1}{N}}), &\text{if $0<\alpha<\frac{1}{2}$,}\\
-2\cos(2\pi \beta)q^{\frac{1}{2}}+\mathcal{O}(q),&\text{if $\alpha=\frac{1}{2}$.}
\end{cases}
\end{align*}
\end{lemma}

\begin{proof}
The modular transformation $\vartheta(z;\tau+1)=e^{\frac{2\pi i}{8}}\vartheta(z;\tau)$ yields $\mu_0(z; \tau+1)=e^{-\frac{2\pi i}{8}}\mu_0(z; \tau)$. Using this and Proposition \ref{prop2} \emph{(1)}, we obtain the $N$ -- periodicity of $\tau\longmapsto\eta^3(\tau)\mu_0(\alpha\tau+\beta;\tau)$.

By Proposition \ref{prop2} \emph{(1)} and \emph{(2)}, we can assume $0\leq\alpha\leq\frac{1}{2}$ for the rest of the proof.
We have
\begin{align*}
|q^me^{2\pi i(\alpha\tau+\beta)}|=e^{-2\pi(m+\alpha)\text{Im}(\tau)}
\begin{cases}
<1, &\text{if $m\in\Z_{>0}$,}\\
>1, &\text{if $m\in\Z_{<0}$,}
\end{cases}
\end{align*}
and 
\begin{align*}
\frac{1}{1-q^me^{2\pi i(\alpha\tau+\beta)}}=
\begin{cases}
\displaystyle \sum_{k=0}^\infty \left(q^{m+\alpha}e^{2\pi i\beta}\right)^k, &\text{if $m\in\Z_{>0}$,}\\
-\displaystyle \sum_{k=1}^\infty \left(q^{-m-\alpha}e^{-2\pi i\beta}\right)^k, &\text{if $m\in\Z_{<0}$.}
\end{cases}
\end{align*}
So we may write
\begin{align}
&\sum_{m\in\Z}\frac{(-1)^mq^{\frac{m^2+m}{2}}e^{2\pi i m (\alpha\tau+\beta)}}{1-q^me^{2\pi i  (\alpha\tau+\beta)}} \label{eqMu}\\
&=\frac{1}{1-q^\alpha e^{2\pi i\beta}}
+\sum_{m=1}^\infty (-1)^mq^{\frac{m^2+m}{2}+\alpha m}e^{2\pi i m \beta}\sum_{k=0}^\infty \left(q^{m+\alpha}e^{2\pi i\beta}\right)^k+\label{eq123}\\
&+\sum_{m=1}^\infty (-1)^{m+1}q^{\frac{m^2-m}{2}-\alpha m}e^{-2\pi i m \beta}\sum_{k=1}^\infty \left(q^{m-\alpha}e^{-2\pi i\beta}\right)^k.\nonumber
\end{align}
The exponents of $q$ in the first sum (over $m$) are clearly positive. The exponents of $q$ in the second sum are 
\[
\frac{m^2-m}{2}-\alpha m+k(m-\alpha)\geq\frac{m^2-m}{2}-\alpha m+(m-\alpha)=\left(\frac{m}{2}-\alpha\right)(m+1)\geq 0
\]
and its Fourier expansion starts with $e^{-4\pi i\beta}q^{1-2\alpha}+\dots$.
The first term of \eqref{eq123} may be rewritten as (if $\alpha >0$) 
\[
\frac{1}{1-q^\alpha e^{2\pi i\beta}}=\sum_{k=0}^\infty \left(q^{\alpha}e^{2\pi i\beta}\right)^k=1+\mathcal{O}(q^\alpha).
\]

Thus, no negative powers of $q$ occur in \eqref{eqMu}. The constant term of its Fourier expansion is
\begin{align}\label{bel}
\begin{cases}
\displaystyle \frac{1}{1-e^{2\pi i\beta}} , &\text{if $ \alpha=0$,}\\
1,\hspace{2cm} &\text{if $0<\alpha<\frac{1}{2}$,}\\
1+e^{-4\pi i\beta}, &\text{if $\alpha=\frac{1}{2}$.}
\end{cases}
\end{align}

By the definition of $\mu_0$, the term 
\begin{equation}\label{eqterm}
\frac{ie^{\pi i(\alpha\tau+\beta)}}{\vartheta(\alpha\tau+\beta;\tau)}
\end{equation}
remains to be considered: Recalling $0\leq\alpha\leq\frac{1}{2}$, we note that the smallest exponent of $q$ in 
\[
\vartheta(\alpha\tau+\beta;\tau)=q^{-\frac{\alpha^2}{2}}\sum_{\nu\in\frac{1}{2}+\Z}q^{\frac{(\nu+\alpha)^2}{2}}e^{2\pi i\nu(\beta+\frac{1}{2})}
\]
occurs for $\nu=-\frac{1}{2}$ for $\alpha>0$, and $\nu=\pm\frac{1}{2}$ for $\alpha=0$, respectively. Therefore, the Fourier expansion of \eqref{eqterm} starts with
\begin{align}\label{bell}
\begin{cases}
\displaystyle \frac{e^{\pi i\beta}}{e^{\pi i\beta}-e^{-\pi i\beta}}\cdot q^{-\frac{1}{8}}+\dots , &\text{if $\alpha=0$,}\\
-e^{2\pi i\beta}q^{-\frac{1}{8}+\alpha}+\dots, \hspace{0.23cm}&\text{if $0<\alpha\leq\frac{1}{2}$.}\\
\end{cases}
\end{align}
Combining \eqref{bel} and \eqref{bell} finishes the proof.
\end{proof}

\section{$M_{n|h}$}\label{sec3}

To motivate the definition of the main object of our interest, we start by reformulating the left -- hand side of \eqref{eqre}.

\begin{lemma}\label{lem144}
For $N\in\Z_{\geq 1}$ a complete set of right coset representatives of $\Gamma_1(N)$ in $\Gamma_0(N)$ is given by  
\[
\left\{\begin{pmatrix} a& b\\ N & k\end{pmatrix}: k\in (\Z/N\Z)^\times\right\},
\]
where $a,b\in\Z$ are chosen such that $ak-bN=1$ holds.
\end{lemma}
\begin{remark}
Let $\gamma=\begin{psmallmatrix} a& b\\ N & k\end{psmallmatrix}\in\Gamma_0(N)$ and $\gamma'=\begin{psmallmatrix} a'& b'\\ N & k\end{psmallmatrix}\in\Gamma_0(N)$, $k\in (\Z/N\Z)^\times$, be two matrices with the same bottom row. Then we have $\gamma\gamma'^{-1}=\begin{psmallmatrix} 1&*\\ 0 & *\end{psmallmatrix}\in\Gamma_1(N)$, so $\gamma$ and $\gamma'$ belong to the same right coset of $\Gamma_1(N)$ in $\Gamma_0(N)$.
\end{remark}
\begin{proof}[Proof of Lemma \ref{lem144}]
Let $\gamma_1=\begin{psmallmatrix} a_1& b_1\\ N & k_1\end{psmallmatrix}\in\Gamma_0(N)$ and $\gamma_2=\begin{psmallmatrix} a_2& b_2\\ N & k_2\end{psmallmatrix}\in\Gamma_0(N)$, $k_1,k_2\in (\Z/N\Z)^\times$, be two representatives belonging to the same right coset: We have 
\[
\Gamma_1(N)\ni\gamma_1\gamma_2^{-1}=\begin{pmatrix} a_1k_2-b_1N& *\\ * & *\end{pmatrix},
\]
i.e. $a_1k_2\equiv 1\hspace{0.1cm}(\text{mod }N)$. 

From $1=\det (\gamma_1)\equiv a_1 k_1\hspace{0.1cm}(\text{mod }N)$ and $(a_1,N)=1$ we obtain $k_1\equiv k_2 \hspace{0.1cm}(\text{mod }N)$. 

Thus, $\begin{psmallmatrix} a& b\\ N & k\end{psmallmatrix}$, $k\in (\Z/N\Z)^\times$, are representatives of $\varphi(N)$ disjoint right cosets. Since the index is $[\Gamma_0(N):\Gamma_1(N)]=\varphi(N)$, these have to be all.
\end{proof}

\begin{lemma}
Let $h$ and $n$ be positive integers such that $h|n$ and set $N\coloneqq nh$. Then a complete set of right coset representatives of $\Gamma_0(N)$ in $\Gamma_0(n)$ is given by 
\[
\left\{\begin{pmatrix} 1& 0\\ \ell n & 1\end{pmatrix}: \ell\in \Z/h\Z\right\}.
\]
\end{lemma}
\begin{proof}
Let $\gamma_1=\begin{psmallmatrix} 1& 0\\ \ell_1 n & 1\end{psmallmatrix}\in\Gamma_0(n)$ and $\gamma_2=\begin{psmallmatrix} 1& 0\\ \ell_2 n & 1\end{psmallmatrix}\in\Gamma_0(n)$, $\ell_1,\ell_2\in \Z/h\Z$, be two representatives belonging to the same right coset: We have 
\[
\Gamma_0(N)\ni\gamma_1\gamma_2^{-1}=\begin{pmatrix} 1& 0\\ (\ell_1-\ell_2) n& 1\end{pmatrix},
\]
i.e. $(\ell_1-\ell_2)n\equiv 0\hspace{0.1cm} ( \text{mod }N)$, or, equivalently,  $\ell_1\equiv\ell_2 \hspace{0.1cm}( \text{mod }h)$. 

Thus, $\begin{psmallmatrix} 1& 0\\ \ell n & 1\end{psmallmatrix}$, $\ell\in \Z/h\Z$, are representatives of $h$ disjoint right cosets.

Since $n$ and $N$ have the same prime factors, the index is 
\[
[\Gamma_0(n):\Gamma_0(N)]=\frac{[\SLZ:\Gamma_0(N)]}{[\SLZ:\Gamma_0(n)]}=\frac{N}{n}=h,
\]
so we found all representatives.
\end{proof}
\begin{cor}\label{kor50}
Let $h$ and $n$ be positive integers such that $h|n$ and set $N\coloneqq nh$. Then a complete set of right coset representatives of $\Gamma_1(N)$ in $\Gamma_0(n)$ is given by 
\[
\left\{\begin{pmatrix} a& b\\ N & k\end{pmatrix}\cdot\begin{pmatrix} 1& 0\\\ell n & 1\end{pmatrix}:  k\in(\Z/N\Z)^\times, \ell\in \Z/h\Z\right\},
\]
where $a,b\in\Z$ are chosen such that $ak-bN=1$ holds.
\end{cor}

\begin{definition}\cite[p. 7]{ChengAuto}
Let $h$ and $n$ be positive integers and set $N\coloneqq nh$. 

For $\gamma\coloneqq\begin{psmallmatrix} a & b \\ c & d \end{psmallmatrix}\in M_2(\Z)$ we define $\rho_{n|h}(\gamma)\coloneqq e^{-2\pi i\frac{cd}{N}}$.
\end{definition}

\begin{lemma}\label{lemrho}
Let $h$ and $n$ be positive integers such that $h|n$. Let $\gamma_1\coloneqq\begin{psmallmatrix} a_1 & b_1 \\ c_1 & d_1 \end{psmallmatrix}\in M_2(\Z)$, where $n|c_1$ and $d_1^2\equiv  1\hspace{0.1cm} (\mathrm{mod}\hspace{0.1cm} h)$, and $\gamma_2\coloneqq\begin{psmallmatrix} a_2 & b_2 \\ c_2 & d_2 \end{psmallmatrix}\in \Gamma_0(n)$.

Then we have $\rho_{n|h}(\gamma_1\gamma_2)=\rho_{n|h}(\gamma_1)\rho_{n|h}(\gamma_2)$.
\end{lemma}
\begin{proof}
First note $\gamma_1\gamma_2=\begin{psmallmatrix} * & * \\ c_1a_2+d_1c_2 & c_1b_2+d_1d_2 \end{psmallmatrix}$.
Since $c_1^2$, $c_1c_2\equiv 0 \hspace{0.1cm}(\text{mod }nh)$ holds, we have 
\begin{align*}
(c_1a_2+d_1c_2)(c_1b_2+d_1d_2)-c_1d_1-c_2d_2
&\equiv c_1d_1(a_2d_2-1)+c_2d_2(d_1^2-1)\\
&\equiv c_1d_1 b_2c_2+c_2d_2(d_1^2-1)\\
&\equiv 0 \hspace{0.1cm}(\text{mod }nh).\end{align*}\end{proof}
Let $h$ and $n$ be positive integers such that $h|n$ and set $N\coloneqq nh$. Proposition \ref{prop2} \emph{(1)} and Lemma \ref{lemrho} imply that 
\begin{equation}\label{defi5}
M_{n|h}(\tau)\coloneqq -\frac{24}{[\SLZ:\Gamma_1(N)]}\sum_{\gamma=\begin{psmallmatrix} a & b \\ c & d\end{psmallmatrix}\in\Gamma_1(N)\backslash\Gamma_0(n)}e^{-2\pi i\frac{cd}{N}}\mu_0\Bigl(\frac{c}{N}\tau+\frac{d}{N};\tau\Bigr)
\end{equation}
is well -- defined.

Plugging in the coset representatives from Corollary \ref{kor50} yields
\begin{align}
M_{n|h}(\tau)&=
-\frac{24}{[\SLZ:\Gamma_1(N)]}\sum_{k\in(\Z/N\Z)^\times}\sum_{\ell\in\Z/h\Z}e^{-2\pi i\frac{\ell k^2}{h}}\mu_0\Bigl(\frac{\ell k}{h}\tau+\frac{k}{N};\tau\Bigr)\label{eq27}\\
&=-\frac{24}{[\SLZ:\Gamma_1(N)]}\sum_{k\in(\Z/N\Z)^\times}\sum_{\ell\in\Z/h\Z}e^{-2\pi i\frac{\ell k}{h}}\mu_0\Bigl(\frac{\ell}{h}\tau+\frac{k}{N};\tau\Bigr).\label{eqmei}
\end{align}
Corollary \ref{cor3} and Lemma \ref{lemvan} show that the constant term in the Fourier expansion of $\eta^3(\tau)M_{n|h}(\tau)$ is $-2$.

Let $h|(24,n)$. Then $k^2\equiv 1\hspace{0.1cm}(\text{mod }h)$ holds for all $k\in(\Z/n\Z)^\times$, \cite[p. 345]{Gannon}. (We have 
\begin{align*}
k^2\equiv 1\hspace{0.1cm} (\text{mod }8),&\text{  if  }h\text{  is even},\\
\text{and}\hspace{0.5cm}k^2\equiv 1\hspace{0.1cm}(\text{mod }3),&\text{  if  }3|h.)
\end{align*}
Thus, we can rewrite \eqref{eq27} as 
\begin{equation}\label{eqpg10}
M_{n|h}(\tau)=-\frac{24}{[\SLZ:\Gamma_1(N)]}\sum_{\ell\in\Z/h\Z}e^{-2\pi i\frac{\ell }{h}}\sum_{k\in(\Z/N\Z)^\times}\mu_0\Bigl(\frac{\ell k}{h}\tau+\frac{k}{N};\tau\Bigr).
\end{equation}

Furthermore, by Lemma \ref{lemrho}, we have the following result.
\begin{cor}\cite[p. 256]{BringmannMaass}
Let $h$ and $n$ be positive integers such that $h|(24,n)$.

Then $\rho_{n|h}:\Gamma_0(n)\longrightarrow \C^\times$ is a group homomorphism.
\end{cor}
\begin{example}\label{ex1}
Let $h=1$. Then $N=n$ and 
\begin{align}\label{eqmn1}
M_{n|1}(\tau)
&=-\frac{24}{[\SLZ:\Gamma_1(N)]}\sum_{\substack{1\leq k\leq N \\(k,N)=1}}\mu_0\Bigl(\frac{k}{N};\tau\Bigr)\nonumber\\
&=-\frac{48}{[\SLZ:\Gamma_1(N)]}\cdot\frac{1}{\eta^3(\tau)}\cdot\Bigl(\sum_{d|N}\mu(d)\Lambda_{\frac{N}{d}}(\tau)\Bigr)+\frac{1}{[\SLZ:\Gamma_0(N)]}H(\tau),
\end{align}
where we have used Corollary \ref{cor2} and $\varphi(N)=[\Gamma_0(N):\Gamma_1(N)]$.
\end{example}
To obtain a similar formula for $h>1$, we need more information about $\mu_0$ and $M_{n|h}$. This is the topic of the next section.

\section{The completion of $\mu_0$ and $M_{n|h}$}\label{compl}
The completion of $\mu_0$ is defined as \cite[pp. 5 -- 6]{Super1}, \cite[pp. 15 -- 18]{Zwegersthesis}
\[
\widehat{\mu}_0(z;\tau)\coloneqq \mu_0(z;\tau)-\frac{1}{2}R(0;\tau),
\]
where $R(0;\tau)$ is given by 
\[
R(0;\tau)=-i\int_{-\bar{\tau}}^{i\infty}\frac{\eta^3(w)}{\sqrt{-i(w+\tau)}}dw.
\]
\begin{prop}\label{prop9}\cite[p. 5]{Super1}, \cite[p. 15]{Zwegersthesis}
$\widehat{\mu}_0(z;\tau)$ satisfies
\begin{enumerate}
\item $\widehat{\mu}_0(z+m\tau+n;\tau)=\widehat{\mu}_0(z;\tau)$ for all $m, n\in\Z$,
\item $\widehat{\mu}_0(-z;\tau)=\widehat{\mu}_0(z;\tau)$,
\item$\displaystyle\eta^3\Bigl(\frac{a\tau+b}{c\tau+d}\Bigr)\cdot\widehat{\mu}_0\Bigl(\frac{z}{c\tau+d};\frac{a\tau+b}{c\tau+d}\Bigr)=(c\tau +d)^2\cdot\eta^3(\tau)\cdot\widehat{\mu}_0(z;\tau)$ for all $\begin{psmallmatrix} a& b\\ c & d\end{psmallmatrix}\in\mathrm{SL}_2(\Z)$.
\end{enumerate}
\end{prop}
We denote the completion of $M_{n|h}$ by $\widehat{M}_{n|h}$.

\begin{lemma}\label{lemtrafo}
Let $h$ and $n$ be positive integers such that $h|(24,n)$.

Then, for all $\begin{psmallmatrix} a& b\\ c & d\end{psmallmatrix}\in\Gamma_0(n)$, we have 
\begin{align}\label{eqtrafo}
\eta^3\Bigl(\frac{a\tau+b}{c\tau+d}\Bigr)\cdot \widehat{M}_{n|h}\Bigl(\frac{a\tau+b}{c\tau+d}\Bigr)=e^{2\pi i \frac{cd}{N}}\cdot(c\tau+d)^2\cdot\eta^3(\tau)\cdot\widehat{M}_{n|h}(\tau).
\end{align}
\end{lemma}
\begin{proof}
Using the completion of \eqref{eqmei} and Proposition \ref{prop9} \emph{(3)}, we compute 
\begin{align}\label{eqneu}
-&\frac{[\SLZ:\Gamma_1(N)]}{24}\cdot\eta^3\Bigl(\frac{a\tau+b}{c\tau+d}\Bigr)\cdot \widehat{M}_{n|h}\Bigl(\frac{a\tau+b}{c\tau+d}\Bigr)\nonumber\\
&=\eta^3\left(\frac{a\tau+b}{c\tau+d}\right)\cdot\sum_{k\in(\Z/N\Z)^\times}\sum_{\ell\in\Z/h\Z}e^{-2\pi i\frac{\ell k}{h}}\widehat{\mu}_0\Bigl(\frac{(\ell an+kc)\tau+(\ell bn+kd)}{N(c\tau+d)};\frac{a\tau+b}{c\tau+d}\Bigr)\nonumber\\
&=(c\tau+d)^2\cdot\eta^3(\tau)\cdot\sum_{k\in(\Z/N\Z)^\times}\sum_{\ell\in\Z/h\Z}e^{-2\pi i\frac{\ell k}{h}}\widehat{\mu}_0\Bigl(\frac{(\ell an+kc)\tau+(\ell bn+kd)}{N};\tau\Bigr).
\end{align}
If we set $k'\coloneqq \ell bn+kd$ and $\ell'\coloneqq \ell a +k\frac{c}{n}$, Lemma \ref{lemrho} shows 
\[
e^{-2\pi i\frac{\ell'nk'}{N}}=e^{-2\pi i\frac{\ell nk}{N}}\cdot e^{-2\pi i\frac{cd}{N}},
\]
or, equivalently,
\[
e^{-2\pi i\frac{\ell k}{h}}=e^{2\pi i\frac{cd}{N}}\cdot e^{-2\pi i\frac{\ell'k'}{h}}.
\]
Further, the map
\begin{align*}
(\Z/N\Z)^\times\times (\Z/h\Z)&\longrightarrow(\Z/N\Z)^\times\times (\Z/h\Z)\\
(k, \ell)&\longmapsto (k,\ell)\cdot \begin{pmatrix} d& \frac{c}{n}\\ nb & a \end{pmatrix}
\end{align*}
is a bijection. Substituting $(k, \ell)$ by $(k',\ell')$ finally yields 
\begin{align*}
-&\frac{[\SLZ:\Gamma_1(N)]}{24}\cdot\eta^3\Bigl(\frac{a\tau+b}{c\tau+d}\Bigr)\cdot \widehat{M}_{n|h}\Bigl(\frac{a\tau+b}{c\tau+d}\Bigr)\\
&=e^{2\pi i\frac{cd}{N}}\cdot (c\tau+d)^2\cdot\eta^3(\tau)\cdot\sum_{k'\in(\Z/N\Z)^\times}\sum_{\ell'\in\Z/h\Z}e^{-2\pi i\frac{\ell' k'}{h}}\widehat{\mu}_0\Bigl(\frac{\ell'}{h}\tau+\frac{k'}{N};\tau\Bigr)\\
&=-\frac{[\SLZ:\Gamma_1(N)]}{24}\cdot e^{2\pi i\frac{cd}{N}}\cdot (c\tau+d)^2\cdot \eta^3(\tau)\cdot\widehat{M}_{n|h}(\tau).
\end{align*}
\end{proof}

Now the motivation behind the definition 
\[
\widehat{M}_{n|h}(\tau)=-\frac{24}{[\SLZ:\Gamma_1(N)]}\sum_{\gamma=\begin{psmallmatrix} a & b \\ c & d\end{psmallmatrix}\in\Gamma_1(N)\backslash\Gamma_0(n)}e^{-2\pi i\frac{cd}{N}}\widehat{\mu}_0\Bigl(\frac{c}{N}\tau+\frac{d}{N};\tau\Bigr)
\]
becomes clear: We \emph{lift} the function $\tau\longmapsto\widehat{\mu}_0\left(\frac{1}{N};\tau\right)$ which is a harmonic Maass form of weight $\frac{1}{2}$ on $\Gamma_1(N)$ to a harmonic Maass form of weight $\frac{1}{2}$ on $\Gamma_0(n)$ by summing over a complete set of right coset representatives of $\Gamma_1(N)$ in $\Gamma_0(n)$ and applying the slash -- operator \cite[p. 140]{BringmannBuch}, \cite[p. 198]{KK}.

\begin{prop}\label{propMhat}
Let $h>1$ and $n$ be positive integers such that $h|(24,n)$.

Then $\eta^3\cdot M_{n|h}=\eta^3\cdot\widehat{M}_{n|h}$ is a holomorphic modular form of weight $2$ on $\Gamma_0(n)$ with multiplier $\rho_{n|h}^{-1}$, i.e. \eqref{eqtrafo} holds.
\end{prop}
\begin{proof}
Since $h>1$, we have 
\[
\sum_{\ell\in\Z/h\Z}e^{-2\pi i\frac{\ell }{h}}=0.
\]
So the sum of the coefficients of $\mu_0$ in \eqref{eqpg10} vanishes. This means that $\widehat{M}_{n|h}=M_{n|h}$ is a holomorphic function on $\mathbb{H}$.

The transformation formula for $\widehat{M}_{n|h}$ has already been established in Lemma \ref{lemtrafo}.

Finally, by Lemma \ref{lemvan}, $\eta^3\cdot M_{n|h}$ is holomorphic at every cusp of $\Gamma_0(n)$, which concludes the proof of the proposition.
\end{proof}

An explicit description of $M_{n|h}$ is given by the following Proposition. It serves as an analogue of \eqref{eqmn1}, now for $h>1$.
\begin{prop}\label{lem99}
Let $h>1$ and $n$ be positive integers such that $h|(24,n)$.
Then we have 
\[
\widehat{M}_{n|h}(\tau)=M_{n|h}(\tau)=-\frac{48}{[\mathrm{SL}_2(\Z):\Gamma_1(N)]}\cdot\frac{1}{\eta^3(\tau)}\cdot\sum_{\ell\in\Z/h\Z}e^{-2\pi i\frac{\ell}{h}}\sum_{d|N}\mu(d)\bigl(\Lambda_{\frac{N}{d}}\big\vert_{2}\begin{psmallmatrix} 1 & 0 \\ \ell n& 1\end{psmallmatrix} \bigr)(\tau).
\]
\end{prop}
\begin{proof}
We rewrite the completed version of \eqref{eqpg10} using Proposition \ref{prop9} \emph{(3)} and Corollary \ref{cor2}:
\begin{align*}
-&\frac{[\mathrm{SL}_2(\Z):\Gamma_1(N)]}{24}\cdot\eta^3(\tau)\cdot \widehat{M}_{n|h}(\tau)\\
&=(\ell n\tau+1)^{-2}\cdot\eta^3\Bigl(\frac{\tau}{\ell n\tau+1}\Bigr)\cdot\sum_{\ell\in\Z/h\Z}e^{-2\pi i\frac{\ell }{h}}\sum_{k\in(\Z/N\Z)^\times}\widehat{\mu}_0\Bigl(\frac{k}{N};\frac{\tau}{\ell n\tau+1}\Bigr)\\
&=2\cdot\sum_{\ell\in\Z/h\Z}e^{-2\pi i\frac{\ell}{h}}\sum_{d|N}\mu(d)\bigl(\Lambda_{\frac{N}{d}}\big\vert_{2}\begin{psmallmatrix} 1 & 0 \\ \ell n& 1\end{psmallmatrix} \bigr)(\tau)-\frac{\varphi(N)}{24}\eta^3(\tau)\widehat{H}(\tau)\cdot\sum_{\ell\in\Z/h\Z}e^{-2\pi i\frac{\ell}{h}}\\
&=2\cdot\sum_{\ell\in\Z/h\Z}e^{-2\pi i\frac{\ell}{h}}\sum_{d|N}\mu(d)\bigl(\Lambda_{\frac{N}{d}}\big\vert_{2}\begin{psmallmatrix} 1 & 0 \\ \ell n& 1\end{psmallmatrix} \bigr)(\tau).
\end{align*}\end{proof}
We recall the following result on the behavior of $\Lambda_{m}$ at cusps:
\begin{lemma}\label{lem100}\cite[p. 49]{mod}
Let $m\in\Z_{\geq 1}$ and $\begin{psmallmatrix} a & b \\ c& d\end{psmallmatrix} \in\mathrm{SL}_2(\Z)$. Then we have 
\[
\bigl(\Lambda_{m}\big\vert_{2}\begin{psmallmatrix} a & b \\ c& d\end{psmallmatrix} \bigr)(\tau)=m\cdot G_2(\tau)-g^2\cdot G_2\bigl(\frac{g^2\tau+rg}{m}\bigr),
\]
where $g\coloneqq (c,m)$ and $r, s\in\Z$ are chosen such that $r\frac{c}{g}+s\frac{m}{g}=d$ holds.
\end{lemma}

\section{Identification with the Mathieu -- McKay -- Thompson series $H_g$ for the case $h_g=1$}\label{sec5}
Let $g\in M_{24}$. We abbreviate $n=n_g$, $h=h_g$, $N=N_g$ (Table \ref{Table1}), $M_g=M_{n|h}$ and consider the conjugacy classes of ${M}_{24}$, where $h=1$, i.e. $N=n$, holds.

\begin{prop}\label{main1}
For $[g]=2A$, $3A$, $4B$, $5A$, $6A$, $7AB$, $8A$ we have $H_g=M_g$.
\end{prop}
\begin{remark}\cite{Sage}
Note that $S_2(\Gamma_0(N))=\{0\}$ holds in all these cases.
\end{remark}
\begin{proof}[Proof of Proposition \ref{main1}]
Let $[g]=2A$, $3A$, $5A$, $7AB$: Then $N$ is prime and we obtain $[\SLZ:\Gamma_1(N)]=N^2-1$ and $[\SLZ:\Gamma_0(N)]=N+1$.
By \eqref{eqmn1}, we conclude that
\begin{equation}\label{eqmg}
M_g=-\frac{48}{N^2-1}\cdot\frac{1}{\eta^3}\cdot\Lambda_N+\frac{1}{N+1}H.
\end{equation}
Comparing \eqref{eqmg} with the Mathieu -- McKay -- Thompson series $H_g$, as defined in \eqref{HHH}, yields $M_g=H_g$. 

The other conjugacy classes can be treated similarly.
\end{proof}
Let us turn our attention to the conjugacy classes $11A$, $14AB$, $15AB$. Here, $S_2(\Gamma_0(N))$ is one -- dimensional and spanned by a cusp form $f_N(\tau)=q+\mathcal{O}(q^2)$, \cite{Sage}. Explicit formulas are \cite[p. 650 -- 651]{ChengK3}, \cite[pp. 92 -- 93]{Dumm}, \cite[pp. 5 -- 6]{Borcherds}
\begin{align*}
f_{11}(\tau)&=\eta^2(\tau)\eta^2(11\tau),\\
f_{14}(\tau)&=\eta(\tau)\eta(2\tau)\eta(7\tau)\eta(14\tau),\\
f_{15}(\tau)&=\eta(\tau)\eta(3\tau)\eta(5\tau)\eta(15\tau).\\
\end{align*}
Using \eqref{eqmn1} to evaluate $M_g$, we obtain the following Proposition.
\begin{prop}\label{222}
For $[g]=11A$, $14AB$, $15AB$ we have 
\[
H_g=M_g+\frac{48N}{[\mathrm{SL}_2(\Z):\Gamma_1(N)]}\cdot\frac{f_N}{\eta^3}.
\]
\end{prop}
Finally, let $[g]=23AB$. Here $S_2(\Gamma_0(23))$ is two -- dimensional \cite{Sage} and spanned by \cite[p. 32]{Proof}
\begin{align*}
f_{23,1}(\tau)&\coloneqq\frac{\eta^3(\tau)\eta^3(23\tau)}{\eta(2\tau)\eta(46\tau)}+3\eta^2(\tau) \eta^2(23\tau)+4\eta(\tau)\eta(2\tau) \eta(23\tau)\eta(46\tau)+4\eta^2(2\tau)\eta^2(46\tau),\\
f_{23,2}(\tau)&\coloneqq \eta^2(\tau) \eta^2(23\tau).
\end{align*}
\begin{prop}
For $[g]=23AB$ we have 
\[
H_g=M_g+\frac{23f_{23,1}+69 f_{23,2}}{11\eta^3}.
\]
\end{prop}
The results of this section show a pattern similar to those of \cite[p. 7]{Borcherds}.

\section{Identification with the Mathieu -- McKay -- Thompson series $H_g$ for the case $h_g>1$}\label{sec6}
Let $g\in M_{24}$, where $h_g>1$, i.e. $\chi_g=0$, holds. So the Mathieu -- McKay -- Thompson series $H_g$ is 
\[
H_g=-\frac{F_g}{\eta^3}.
\]

Once again, let $n=n_g$, $h=h_g$, $N=N_g$ and $M_g=M_{n|h}$.
\begin{example}\label{exwerf}
Let $[g]=2B$ (here $n=h=2)$. Using Proposition \ref{lem99} and Lemma \ref{lem100}, we may compute 
\[
\eta^3(\tau)M_{2B}(\tau)=-4\bigl(\Lambda_4(\tau)-\Lambda_2(\tau)-4G_2(\tau)+4G_2\bigl(\tau+\frac{1}{2}\bigr)+\Lambda_2(\tau)\bigr)=-16\bigl(G_2\bigl(\tau+\frac{1}{2}\bigr)-4G_2(4\tau)\bigr).
\]
Using \cite[p. 145]{Koblitz}
\[
G_2\bigl(\tau+\frac{1}{2}\bigr)=-G_2(\tau)+6G_2(2\tau)-4G_2(4\tau)
\]
and 
\[
F_{2B}(\tau)=-24\Lambda_2(\tau)+8\Lambda_4(\tau),
\]
we see
\[
\eta^3(\tau)M_{2B}(\tau)=-F_{2B}(\tau)=\eta^3(\tau)H_{2B}(\tau)
\]
and $H_{2B}=M_{2B}$.
\end{example}
The proof of $H_{4A}=M_{4A}$ is analogous.

To consider the other conjugacy classes, we use the theory presented in Section \ref{compl}.

By Proposition \ref{propMhat}, $\eta^3\cdot M_g$ is a holomorphic modular form of weight $2$ on $\Gamma_0(n)$ with multiplier $\rho_{n|h}^{-1}$. The same holds for $-F_g=\eta^3\cdot H_g$, as noted in Section \ref{sect1}.
\begin{prop}\label{lemwichtig}
Let $g\in M_{24}$ where $h>1$. Then $G_g\coloneqq \eta^3\cdot(H_g-M_g)$ is a holomorphic cusp form of weight $2$ on $\Gamma_0(n)$ with multiplier $\rho_{n|h}^{-1}$. It satiesfies 
\[
G_g\Bigl(\frac{a\tau+b}{c\tau+d}\Bigr)=e^{2\pi i \frac{cd}{N}}\cdot(c\tau+d)^2\cdot G_g(\tau)
\]
for all $\begin{psmallmatrix} a& b\\ c & d\end{psmallmatrix}\in\Gamma_0(n)$.
\end{prop}
\begin{remark}\label{rem}
We may abbreviate this by writing $G_g\in S_2(\Gamma_0(n),\rho_{n|h}^{-1})$. Note that it implies $G_g\in S_2(\Gamma_0(N))$.
\end{remark}
\begin{proof}[Proof of Proposition \ref{lemwichtig}]
The only thing left to be checked is the growth condition at the cusps: By \cite[p. 21]{ChengRade}, the cusps of $\Gamma_0(n)$ are $\displaystyle\{i\infty\}\cup\left\{\frac{1}{d'}: d'|n, d'\neq n\right\}$.

First consider such a non -- infinite cusp $\frac{1}{d'}=\begin{psmallmatrix} 1& 0\\ d' & 1\end{psmallmatrix}i\infty$.
The coefficient $\frac{\ell an+kc}{N}$ of $\tau$ in \eqref{eqneu} then becomes $\frac{\ell n+kd'}{N}=\frac{\ell\frac{n}{d'}+k}{\frac{N}{d'}}\notin\Z$,
which, by Lemma \ref{lemvan}, means that $\eta^3M_g$ vanishes at the cusp $\frac{1}{d'}$.

At the infinite cusp, the constant term of $\eta^3 M_g$ is $-2$, as already noted below \eqref{eqmei}.

Since $-F_g(\tau)=\eta^3(\tau)H_g(\tau)=-2+\mathcal{O}(q)$ also vanishes at all non -- infinite cusps \cite[pp. 274 -- 275]{BringmannMaass}, we conclude that $\eta^3H_g-\eta^3M_g$ vanishes at all cusps (including $i\infty$).
\end{proof}
\begin{prop}\label{proppo}
For $[g]=2B$, $3B$, $4A$, $4C$, $6B$ we have $H_g=M_g$.
\end{prop}
\begin{remark}
The claim for the conjugacy class $2B$ has already been proved in Example \ref{exwerf}. Here we prove it again.
\end{remark}
\begin{remark}\cite[p. 14 -- 15]{Borcherds}
There is no analogue for the conjugacy classes $3B$, $4C$ and $6B$ in \cite{Borcherds}.
\end{remark}
\begin{proof}[Proof of Proposition \ref{proppo}]
For $[g]=2B$, $3B$, $4A$, $4C$ we have $N=4$, $9$, $8$, $16$ respectively, so $S_2(\Gamma_0(N))=\{0\}$, \cite{Sage}. The claim for these conjugacy classes now follows immediately from Proposition \ref{lemwichtig} and Remark \ref{rem}.

Finally, let $[g]=6B$ (here $N=36$). The space $S_2(\Gamma_0(36))$ is one -- dimensional \cite{Sage} and spanned by the cusp form $f_{36}(\tau)=\eta^4(6\tau)$, \cite[pp. 92 -- 93]{Dumm}, \cite[pp. 5 -- 6]{Borcherds}. We have
\[
f_{36}\left(\frac{\tau}{6\tau+1}\right)=e^{-\frac{2\pi i}{6}}(6\tau+1)^2f_{36}(\tau),
\]
so $f_{36}\notin S_2(\Gamma_0(6), \rho^{-1}_{6|6})$, from which we obtain $S_2(\Gamma_0(6), \rho^{-1}_{6|6})=\{0\}$. Using this and Proposition \ref{lemwichtig}, we obtain $G_{6B}=0$ and $H_{6B}=M_{6B}$, as desired.
\end{proof}
Theorem \ref{th2} now follows by combining Proposition \ref{main1} and Proposition \ref{proppo}.

Let us turn our attention to the conjugacy classes $[g]=10A$ (here $N=20$) and $[g]=12A$ (here $N=24$). The spaces $S_2(\Gamma_0(N))$ are one -- dimensional, spanned by a cusp form $f_N(\tau)=q+\mathcal{O}(q^2)$, \cite{Sage}. Explicit formulas are \cite[pp. 92 -- 93]{Dumm}, \cite[pp. 5 -- 6]{Borcherds}
\begin{align*}
f_{20}(\tau)&=\eta^2(2\tau)\eta^{2}(10\tau),\\
f_{24}(\tau)&=\eta(2\tau)\eta(4\tau)\eta(6\tau)\eta(12\tau).
\end{align*}

\begin{prop}\label{lem10}
For $[g]=10A$, $12A$ we have 
\[
H_g=M_g+\frac{96N}{[\mathrm{SL}_2(\Z):\Gamma_1(N)]}\cdot\frac{f_N}{\eta^3}.
\]
\end{prop}
\begin{proof}
Let $[g]=10A$. Using Proposition \ref{lem99} and Lemma \ref{lem100}, we may compute 
\[
\eta^3(\tau)M_{10A}(\tau)=-2-\frac{2}{3}q+\mathcal{O}(q^2).
\]
Since $\eta^3(\tau)H_{10A}(\tau)=-F_{10A}(\tau)=-2+6q+\mathcal{O}(q^2)$ 
holds \cite[p. 330]{Gannon}, we obtain 
\[
S_2(\Gamma_0(20))\ni G_{10A}(\tau)=\eta^3(\tau) H_{10A}(\tau)-\eta^3(\tau) M_{10A}(\tau)=\frac{20}{3}q+\mathcal{O}(q^2)
\]
and $G_{10A}=\frac{20}{3}f_{20}$.

The proof for the conjugacy class 12A is analogous: There, we use 
\[
\eta^3(\tau)M_{12A}(\tau)=-2+0\cdot q+\mathcal{O}(q^2)
\]
 and $\eta^3(\tau)H_{12A}(\tau)=-F_{12A}(\tau)=-2+6q+\mathcal{O}(q^2)$, \cite[p. 330]{Gannon}.
\end{proof}
\begin{cor}
We have 
\begin{align*}
S_2(\Gamma_0(10), \rho^{-1}_{10|2})&=S_2(\Gamma_0(20)),\\
S_2(\Gamma_0(12), \rho^{-1}_{12|2})&=S_2(\Gamma_0(24)).
\end{align*}
\end{cor}
\begin{proof}
Let $[g]=10A$, $12A$. From Proposition \ref{lemwichtig} and Proposition \ref{lem10}, we conclude that
\[
0\neq G_g=\eta^3\cdot(H_g-M_g)\in S_2(\Gamma_0(n), \rho^{-1}_{n|h})\subset S_2(\Gamma_0(N)).
\]
Since $S_2(\Gamma_0(N))$ is one -- dimensional, the claim follows.
\end{proof}

Let $[g]=12B$ (here $n=h=12$).
\begin{prop}\label{let}
We have
\[
H_{12B}(\tau)=M_{12B}(\tau)+6\frac{\eta(2\tau)\eta(3\tau)\eta^2(12\tau)}{\eta^2(\tau)\eta(6\tau)}.
\]
\end{prop}
\begin{proof}
We have
\[
\eta^3(\tau)M_{12B}(\tau)=-2+2q+0\cdot q^2+4q^3+4q^4+\mathcal{O}(q^5)
\]
and \cite[p. 330]{Gannon}
\[
\eta^3(\tau)H_{12B}(\tau)=-F_{12B}(\tau)=-2+8q-6q^2-8q^3+4q^4+\mathcal{O}(q^5),
\]
therefore 
\begin{equation}\label{eqree}
G_{12B}(\tau)=\eta^3(\tau)\cdot(H_{12B}(\tau)-M_{12B}(\tau))= 6q-6q^2-12q^3+0\cdot q^4+\mathcal{O}(q^5).
\end{equation}
To identify $G_{12B}\in S_2(\Gamma_0(12), \rho^{-1}_{12|12})$, consider 
\[
f_{12}(\tau)\coloneqq \frac{\eta(\tau)\eta(2\tau)\eta(3\tau)\eta^4(12\tau)}{\eta(6\tau)},
\]
which, by \cite[p. 794]{Vos}, transforms like an element of $S_{3}(\Gamma_0(12),(\tfrac{-1}{\cdot}))$. By \cite[p. 7]{ChengAuto}, we have 
\[
\eta^2(12\tau)\in S_{1}(\Gamma_0(12),(\tfrac{-1}{\cdot})\rho_{12|12}).
\]
Calculating the order of $\frac{f_{12}(\tau)}{\eta^2(12\tau)}$ at all cusps of $\Gamma_0(12)$ using \cite[p. 34]{koh}
\[
\ord\bigl(\eta(m\tau), \frac{a}{c}\bigr)=\frac{1}{24m}\bigl(\gcd(c,m)\bigr)^2, \hspace{0.5cm}\text{where }m\in\mathbb{N}, c\neq 0, \gcd(a,c)=1,
\]
we conclude that $\frac{f_{12}(\tau)}{\eta^2(12\tau)}\in S_2(\Gamma_0(12), \rho^{-1}_{12|12})$. Its Fourier expansion is 
\[
\frac{f_{12}(\tau)}{\eta^2(12\tau)}=q-q^2-2q^3+0\cdot q^4+\mathcal{O}(q^5).
\]

Comparing the Fourier expansions of $G_{12B}(\tau)$ and $\frac{f_{12}(\tau)}{\eta^2(12\tau)}$ up to the Sturm bound $4$ of the space $M_2(\Gamma_0(12), \rho^{-1}_{12|12})$, \cite[p. 334]{Gannon}, finally shows 
\[
G_{12B}(\tau)=6\frac{f_{12}(\tau)}{\eta^2(12\tau)}.
\]\end{proof}
\begin{remark}
In fact, $S_2(\Gamma_0(12), \rho^{-1}_{12|12})$ is $1$ -- dimensional, spanned by $\frac{f_{12}(\tau)}{\eta^2(12\tau)}$.
\end{remark}

Finally, let $[g]=21AB$ (here $N=63$). The space $S_2(\Gamma_0(63))$ is $5$ -- dimensional, a basis may be given by the cusp forms $f_{63,k}(\tau)=q^k+\mathcal{O}(q^6)$, $1\leq k\leq 5$, \cite{Sage}. 

Analogously to the proof of Proposition \ref{lem10}, now with 
\[
\eta^3(\tau)M_{21AB}(\tau)=\frac{1}{8}(-16-2q+3q^2+4q^3-14q^4+6q^5)+\mathcal{O}(q^6)
\]
and \cite[p. 330]{Gannon}
\[
\eta^3(\tau)H_{21AB}(\tau)=-F_{21AB}(\tau)=-2+5q+3q^2-10q^3-7q^4+6q^5+\mathcal{O}(q^6),
\]
we obtain the following result.
\begin{prop}We have
\[
H_{21AB}=M_{21AB}+\frac{21}{8\eta^3}(2f_{63,1}+f_{63,2}-4f_{63,3}-2f_{63,4}+2f_{63,5}).
\]
\end{prop}
\begin{remark}
In fact, an alternative description is 
\[
H_{21AB}=M_{21AB}-\frac{7}{4}\frac{\eta^3(7\tau)}{\eta(3\tau)\eta(21\tau)}-\frac{21}{8}\frac{\eta^2(3\tau)\eta^2(21\tau)}{\eta^3(\tau)}+\frac{1}{4}\frac{\eta^3(\tau)}{\eta^2(3\tau)}+\frac{3}{2}\frac{\eta^5(3\tau)\eta(7\tau)}{\eta^4(\tau)\eta(21\tau)}.
\]
\end{remark}

%\subsection*{Acknowledgements}

%\sloppy


\begin{thebibliography}{0}


\bibitem{A}
Zafer S. Aygin. \emph{Eisenstein Series, Eta Quotients and Their
Applications in Number Theory}. 2016. \url{https://carleton.scholaris.ca/bitstreams/18159e59-4888-4bdb-a9a4-1f7ac4f4af04/download}.


\bibitem{BringmannMaass}
Kathrin Bringmann, John F. R. Duncan, Larry Rolen. \emph{Maass–Jacobi Poincaré series and Mathieu Moonshine}. 2015. \url{https://www.sciencedirect.com/science/article/pii/S0001870815001796}. 
\bibitem{BringmannBuch}
Kathrin Bringmann, Amanda Folsom, Ken Ono, Larry Rolen. \emph{Harmonic Maass Forms and Mock Modular Forms: Theory and Applications}. 2017.
\bibitem{Bru}
Francois Brunault. \emph{Sturm Bounds for General Congruence Subgroups}. 2021. \url{https://perso.ens-lyon.fr/francois.brunault/recherche/Sturm-bound-general.pdf}. 
\bibitem{Bundschuh}
Peter Bundschuh. \emph{Zahlentheorie}. 2. Auflage. 1992
\bibitem{ChengK3}
Miranda C.N. Cheng. \emph{$K3$ Surfaces, $N=4$ Dyons, and the Mathieu Group $M_{24}$}. 2010. \url{https://arxiv.org/pdf/1005.5415}. 
\bibitem{ChengRade}
Miranda C. N. Cheng, John F. R. Duncan. \emph{On Rademacher Sums, the Largest Mathieu Group, and the Holographic Modularity of Moonshine}. 2011. \url{https://arxiv.org/pdf/1110.3859}. 
\bibitem{ChengAuto}
Miranda C. N. Cheng, John F. R. Duncan. \emph{The Largest Mathieu Group and (Mock) Automorphic Forms}. 2012. \url{https://arxiv.org/pdf/1201.4140}. 
\bibitem{Atlas}
John H. Conway, Robert T. Curtis, Simon P. Norton, Richard. A. Parker, Robert A. Wilson. \emph{ATLAS of Finite Groups}. 1985.
\bibitem{Dumm}
David S. Dummit, Hershy Kisilevsky, John K. S. McKay. \emph{Multiplicative Products of $\eta$ -- Functions}. In: John K. S. McKay (ed.). \emph{Finite Groups -- Coming of Age. Contemporary Mathematics Volume 45}. pp. 89 -- 98.  1985.
\bibitem{DuncanGriffinOno}
John F. R. Duncan, Michael J. Griffin, Ken Ono. \emph{Moonshine}. 2015. \url{http://www.mi.uni-koeln.de/~mgriffin/PDFs/moonshine.pdf}.
\bibitem{Proof}
John F. R. Duncan, Michael J. Griﬃn, Ken Ono. \emph{Proof of the Umbral Moonshine Conjecture}. 2015. \url{http://www.mi.uni-koeln.de/~mgriffin/PDFs/umbralmoonshine.pdf}. 
\bibitem{Note}.
Tohru Eguchi, Kazuhiro Hikami. \emph{Note on twisted elliptic genus of $K3$ surface}. 2011. \url{https://www.sciencedirect.com/science/article/pii/S0370269310012153}. 
\bibitem{Super1}
Tohru Eguchi and Kazuhiro Hikami. \emph{Superconformal algebras and mock theta functions}. 2009. \url{https://iopscience.iop.org/article/10.1088/1751-8113/42/30/304010/pdf}. 
\bibitem{Super2}
Tohru Eguchi, Kazuhiro Hikami. \emph{Superconformal algebras and mock theta functions
2: Rademacher expansion for $K3$ surface}. 2009. \url{https://www.intlpress.com/site/pub/files/fulltext/journals/cntp/2009/0003/0003/CNTP-2009-0003-0003-a004.pdf}. 
\bibitem{Borcherds}
Tohru Eguchi, Kazuhiro Hikami. \emph{Twisted Elliptic Genus for $K3$ and Borcherds Product}. 2012. \url{https://link.springer.com/content/pdf/10.1007/s11005-012-0569-2.pdf}. 
\bibitem{Notes}
Tohru Eguchi, Hirosi Ooguri, Yuji Tachikawa. \emph{Notes on the $K3$ Surface and the Mathieu group $M_{24}$}. 2010. \url{https://arxiv.org/pdf/1004.0956}. 
\bibitem{FischerLieb}
Wolfgang Fischer, Ingo Lieb. \emph{Funktionentheorie}. 5th edition. 1990.
\bibitem{FB}
Eberhard Freitag, Rolf Busam. \emph{Funktionentheorie}. 2nd edition. 1995.
\bibitem{Gaberdiel}
Matthias R. Gaberdiel, Stefan Hohenegger and Roberto Volpato. \emph{Mathieu Moonshine in the elliptic genus of $K3$}. 2010. \url{https://link.springer.com/content/pdf/10.1007/JHEP10\%282010\%29062.pdf}. 
\bibitem{Gaberdiel2}
Matthias R. Gaberdiel, Stefan Hohenegger and Roberto Volpato. \emph{Mathieu twining characters for K3}. 2010. \url{https://arxiv.org/pdf/1006.0221}. 
\bibitem{Gannon}
Terry Gannon. \emph{Much ado about Mathieu}. \url{https://www.sciencedirect.com/science/article/pii/S0001870816307885}. 
\bibitem{Koblitz}
Neal Koblitz. \emph{Introduction to Elliptic Curves and Modular Forms}. 1984.
\bibitem{KK}
Max Koecher, Aloys Krieg. \emph{Elliptische Funktionen und Modulformen}. 2nd edition 2007.
\bibitem{koh}
G. Köhler. \emph{Eta Products and Theta Series Identities}. 2011.
\bibitem{Mumford}
David Mumford. \emph{Tata Lectures on Theta $I$}. 1994
\bibitem{Sage}
W.\thinspace{}A. Stein et~al. \emph{{S}age {M}athematics {S}oftware
({V}ersion 9.3)}. The Sage Development Team. 2021. {\tt
http://www.sagemath.org}.
\bibitem{MATLAB}
The MathWorks Inc. \emph{Matlab ({V}ersion R2025 $b$)}. 2025.
\bibitem{Vos}
G. V. Voskresenskaya. \emph{Dedekind $\eta$ -- Function in Modern Research}. 2018. \url{https://link.springer.com/content/pdf/10.1007/s10958-018-4093-5.pdf}. 
\bibitem{mod}
Sander Zwegers. \emph{Lecture Notes Modular Forms}. Fall 2020/2021.
\bibitem{Zwegerselliptic}
Sander Zwegers. \emph{Notizen zur Vorlesung Elliptische Funktionen}. Fall 2023/2024.
\bibitem{Zwegersthesis}
Sander Zwegers. \emph{Mock Theta Functions. PhD thesis}. 2001. Universiteit Utrecht.
\bibitem{ZwegersMulti}
Sander Zwegers. \emph{Multivariable Appell functions and nonholomorphic Jacobi forms}. 2019. \url{https://link.springer.com/content/pdf/10.1007/s40687-019-0178-0.pdf}. 
\end{thebibliography}
\end{document}